\documentclass[a4paper,11pt]{article}
\usepackage[utf8]{inputenc}
\usepackage[T1]{fontenc}
\usepackage[english]{babel}
\usepackage{amsmath,amssymb,amsthm}
\usepackage[shortlabels]{enumitem} 
\usepackage{comment}
\usepackage{standalone}
\usepackage{mathtools}
\usepackage{fullpage}
\usepackage[dvipsnames]{xcolor}
\usepackage{float}
\usepackage{mathdots}
\usepackage{tikz}
\usepackage[subrefformat=parens,labelformat=parens]{subcaption}

\graphicspath{{./Figuras/}} 
\usetikzlibrary{graphs,graphs.standard}
\usepackage{hyperref}
\usepackage{thmtools}
\usepackage{thm-restate}
\tikzstyle{line} = [draw, thick]

\usepackage{graphicx}

\usepackage{tikz}
\usetikzlibrary{external,calc,positioning,decorations.pathmorphing,decorations.pathreplacing}

\definecolor{TikzVertex0}{HTML}{ec706b}
\definecolor{TikzVertex1}{HTML}{f09033}
\definecolor{TikzVertex2}{HTML}{f7d453}
\definecolor{TikzVertex3}{HTML}{dd74fa}
\definecolor{TikzVertex4}{HTML}{99eeae}
\definecolor{TikzVertex5}{HTML}{e9415a}
\definecolor{TikzVertex6}{HTML}{4fc55f}
\definecolor{TikzVertex7}{HTML}{45b5d7}
\definecolor{TikzVertex8}{HTML}{2867a4}
\definecolor{TikzVertex9}{HTML}{7918d3}

\definecolor{myblue}{RGB}{80,80,160}
\definecolor{mygreen}{RGB}{80,160,80}
\definecolor{myred}{RGB}{255,0,0}
\definecolor{mybrown}{RGB}{139,69,19}

\newtheorem{theorem}             {Theorem}
\newtheorem{lemma}     	[theorem] {Lemma}        
\newtheorem{conjecture}	[theorem] {Conjecture}

\newtheorem{proposition}[theorem] {Proposition}

\newtheorem{observation}[theorem] {Observation}

\newtheorem{claim}{Claim}

\newtheoremstyle{case}{}{}{}{}{\bfseries}{:}{ }{}
\theoremstyle{case}

\numberwithin{subcase}{case}

\begin{document}

\title{On dynamic colorings of planar graphs}

\author{
Juan Guti{\'e}rrez\thanks{This work was partially supported by Fondo Semilla UTEC 2025.}
\and
Grover Ugarte\footnotemark[1]
}
\date{}
\maketitle

\begin{center}
\footnotesize
Department of Computer Science\\
University of Engineering and Technology (UTEC), Lima, Peru\\
E-mail: \texttt{\{jgutierreza,grover.ugarte\}@utec.edu.pe}
\end{center}

\begin{abstract}
An $r$-dynamic coloring of a graph $G$ is a proper vertex
coloring in which every vertex $v$ sees at least
$\min\{r,d_G(v)\}$ distinct colors in its neighborhood.
The least number of colors in such a coloring is denoted by
$\chi_r(G)$.
We prove the sharp upper bound $\chi_r(G)\le r+1$ for maximal
outerplanar graphs when $r\ge5$, and sharp upper bounds for
$r\le4$.
For planar $3$-trees, we establish upper bounds for every $r$,
including $\chi_r(G)\le2r-5$ for $r\ge10$.
Several of these bounds are sharp.
For recursive Eulerian triangulations with at least six vertices,
we prove $\chi_4(G)=\chi_5(G)=6$ and obtain upper bounds for
$r\ge6$.
We also determine exact values and upper bounds for Eulerian
triangulations when $r\le3$ and for triangular grids.
\end{abstract}

We consider finite simple graphs and use standard terminology and
notation~\cite{bondy_graph_2008,diestel_graph_2017}.
For a vertex $v$ of a graph $G$, let $N_G(v)$ be its neighborhood and
let $d_G(v)=|N_G(v)|$. We omit the subscript when the graph is clear.
For a positive integer $k$, put $[k]=\{1,\ldots,k\}$.
If $c$ is a vertex coloring and $X\subseteq V(G)$, write
$c(X)=\{c(x):x\in X\}$.
For a positive integer $r$, an \emph{$r$-dynamic coloring} of $G$ is
a proper vertex coloring $c$ such that
$|c(N_G(v))|\ge\min\{r,d_G(v)\}$ for every $v\in V(G)$.
The least number of colors in such a coloring is the
\emph{$r$-dynamic chromatic number} of $G$, denoted by $\chi_r(G)$.
A graph is \emph{$(k,r)$-colorable} if it has an $r$-dynamic coloring
with at most $k$ colors.

The definition gives $\chi(G)=\chi_1(G)\le\chi_2(G)\le\cdots$,
and $\chi_r(G)=\chi_{\Delta(G)}(G)$ for $r\ge\Delta(G)\ge1$
(see~\cite{LAI20061997}).
Further results on $r$-dynamic coloring are compiled in the survey of Chen et al.~\cite{CHEN202224}.

In this paper, we focus on planar graphs, i.e., graphs that can be drawn in the plane
so that intersections of edges happen only at their ends. By a plane graph we mean
a planar graph together with a fixed planar drawing of it. For general terminology on
planar graphs we refer to the book of Diestel~\cite{diestel_graph_2017}. In particular, a planar triangulation is a
plane graph in which each face is bounded by a triangle.
Song et al. proposed the following conjecture.

\begin{conjecture}[\cite{SONG201447}] \label{conj:song} If $G$ is a planar graph, then
  \[
    \chi_r(G) \leq
    \begin{cases}
      r+3, & \text{if}\;1 \leq r \leq 2,\\
      r+5, & \text{if}\;3 \leq r \leq 7,\\
      \big\lfloor \frac{3r}{2}\big\rfloor+1, & \text{if}\; r \geq 8.
    \end{cases}
  \]
\end{conjecture}

The conjecture holds for $r=1$ by the Four-Color Theorem and for $r=2$
by a result of Chen et al.~\cite{Chen2012dynamic}.
Kim, Lee, and Park~\cite{KimLeePark2013} subsequently proved that
$\chi_2(G)\le4$ for every connected planar graph $G\ne C_5$.
For $r=3$, Loeb et al.~\cite{Loeb2018} proved $\chi_3(G)\le10$,
and Wei and Chen~\cite{WeiChen2026} improved this bound to $9$.
For planar triangulations, Asayama et al.~\cite{ASAYAMA20182988}
proved the sharp bound $\chi_3(G)\le5$.
For $r\geq 8$, Song and Lai~\cite{SongLai2018} established
$\chi_r(G)\leq 2r+16$, which Hu et al.~\cite{Hu2026} improved to $2r+8$.
More recently, Guo and Wu~\cite{GuoWu2026} obtained $\chi_r(G)\leq 2r+7$
for $r\geq 9$. Hu and Duan~\cite{HuDuan2026} confirmed the conjecture
for planar triangulations of diameter two.
For $K_4$-minor-free graphs, Song et al.~\cite{SONG201447} proved
$\chi_r(G)\le\lfloor3r/2\rfloor+1$ for $r\ge4$.
This result applies in particular to outerplanar graphs.

We obtain the following bounds for subclasses of planar graphs.

\begin{itemize}
\item Tight upper bounds for maximal outerplanar graphs
(Section~\ref{sec:mop}), improving the bound of
Song et al.~\cite{SONG201447} for $r\ge5$.
  \item Upper bounds for $\chi_r(G)$ when $G$ is a planar 3-tree (Theorem \ref{teo:planar3tree}) that confirm
 Conjecture~\ref{conj:song} when $r\le12$.
  \item Exact values and upper bounds for $\chi_r(G)$ when $G$ is a planar Eulerian triangulation and $r\leq 3$ (Theorem~\ref{teo:eulerian-r2}) that confirm Conjecture~\ref{conj:song} in this range.
  \item Tight upper bounds for $\chi_r(G)$ for $r\leq 5$ and upper bounds for $r\geq 6$ when $G$ is a recursive Eulerian triangulation
   (Theorem~\ref{teo:eulerian-r4p1}) that confirm Conjecture~\ref{conj:song} when $r\le6$.
   \item Exact values and upper bounds for $\chi_r(G)$ when $G$ is a triangular grid (Theorem~\ref{teo:grids-general}) that confirm Conjecture \ref{conj:song} for this class of graphs.
\end{itemize}
\section{Maximal outerplanar graphs}\label{sec:mop}
A graph is outerplanar if it has an embedding in the plane such that all of its vertices belong
to the boundary of its unbounded face. An outerplanar graph is maximal if the addition of a
new edge makes it nonouterplanar.

For a maximal outerplanar graph \(G\) with at least three vertices,
we have \(\chi_2(G)=3\), since \(G\) is \(3\)-colorable and every
vertex belongs to a triangle. Tokunaga~\cite[Lemma~1]{Tokunaga2013}
proved that \(G\) has a proper \(4\)-coloring in which every cycle of
length four has four distinct colors. Since any three consecutive
neighbors of a vertex form a cycle of length four with that vertex,
this coloring is \(3\)-dynamic. Thus \(\chi_3(G)=3\) if \(G=K_3\),
and \(\chi_3(G)=4\) otherwise. For \(r=4\),
Theorem~\ref{thm:dynamic-outerplanar-uniform} below gives
\(\chi_4(G)\le\chi_5(G)\le6\). This bound is attained by the graph
obtained from a triangle by adding, for each edge, a new vertex
adjacent to its ends. Indeed, this graph has six vertices, maximum
degree four, and diameter two, so every \(4\)-dynamic coloring assigns
distinct colors to all its vertices. 

For $r \geq 5$, we need the following result of Hackmann and Kemnitz
(see Theorem~5 of Fabrici~\cite{Fabrici2007}).

\begin{lemma}\label{lem:mop-light}
Every maximal outerplanar graph \(G\) with at least four vertices
contains an edge \(ab\) with \(d_G(a)=2\) and \(d_G(b)\le3\),
or a path \(a,u,b\) with
\(d_G(a)=d_G(b)=2\) and \(d_G(u)=4\).
\end{lemma}

\begin{theorem}\label{thm:dynamic-outerplanar-uniform}
If \(G\) is a maximal outerplanar graph and \(r\ge5\), then
\(\chi_r(G)\le r+1\). This bound is sharp for each \(r\ge5\).
\end{theorem}

\begin{proof}
Fix \(r\ge5\) and let \(Q=\{1,\ldots,r+1\}\).
Suppose that $G$ is a counterexample of minimum order. Then $|V(G)|\ge r+2$. Fix an outerplane embedding of \(G\).

\begin{claim}\label{eq:mop-ear-degrees}
The neighbors $p,q$ of every vertex of degree two satisfy $d_G(p),d_G(q)\le r$ and $d_G(p)+d_G(q)\ge r+4$.
\end{claim}
\begin{proof}
Suppose that \(x\) has degree two, with neighbors \(p,q\), and let
\(H=G-x\). By minimality, \(H\) has an \(r\)-dynamic coloring
\(\varphi\) from \(Q\).
If \(d_G(p)\ge r+1\), then \(p\) already sees at least \(r\) colors
in \(H\). If also \(d_G(q)\ge r+1\), any color outside
\(\{\varphi(p),\varphi(q)\}\) can be assigned to \(x\), a contradiction.
Otherwise, choose a color outside
\(\{\varphi(q)\}\cup\varphi(N_H(q))\).
This set contains \(\varphi(p)\) and has at most \(r\) colors, so
the coloring extends to \(G\), again a contradiction.
The same argument applies with \(p,q\) interchanged.

Hence \(d_G(p),d_G(q)\le r\).
If \(d_G(p)+d_G(q)\le r+3\), their neighborhoods in \(H\) have a
common vertex, and $
|\varphi(N_H(p))\cup\varphi(N_H(q))|
\le d_G(p)+d_G(q)-3\le r$.
A color outside this union extends \(\varphi\) to \(G\), a contradiction.
\end{proof}
In particular, every neighbor of a vertex of degree two has degree at least four.

Let \(D=\{x\in V(G)\colon d_G(x)=2\}\) and \(J=G-D\).
The set \(D\) is independent, and every vertex has at most two
neighbors in \(D\). Thus \(J\) has at least three vertices and is
maximal outerplane.
If \(|V(J)|=3\), each vertex of \(J\) has degree at most four in
\(G\), contrary to Claim~\ref{eq:mop-ear-degrees}.
Hence \(|V(J)|\ge4\).

\begin{claim}\label{claim:degree2inJ}
    If $a$ is a vertex of degree two in $J$, then $N_G(a)$ induces a path $xuvy$ with $d_G(x)=d_G(y)=2$ and $d_G(u)=d_G(v)=r$.
\end{claim}
\begin{proof}
    
Let \(N_J(a)=\{u,v\}\). Note that \(3\le d_G(a)\le4\).
Moreover, if \(d_G(a)=3\) then the neighbors of degree two of $a$ in $G$ would contradict Claim~\ref{eq:mop-ear-degrees}
so \(d_G(a)=4\).
Its two neighbors in \(D\) can be labeled \(x,y\) so that
$N_G(a)=\{u,v,x,y\},
N_G(x)=\{a,u\}, N_G(y)=\{a,v\}$.
As $d_G(a)=4$, by Claim~\ref{eq:mop-ear-degrees}, we have
$d_G(u)=d_G(v)=r$.
\end{proof}
Lemma~\ref{lem:mop-light} applied to $J$ gives a vertex of degree two in \(J\) adjacent to a vertex \(u\) of degree
at most four. Then \(r=d_G(u)\le d_J(u)+2\le6\).
Hence we may assume that \(r\in\{5,6\}\).

First suppose that \(r=5\).
Note that there is no path \(aub\) in \(J\) with
\(d_J(a)=d_J(b)=2\) and \(d_J(u)=4\).
Indeed, Claim~\ref{claim:degree2inJ} gives $d_G(u)=5$.
Applied to $a$ and $b$, it also gives two distinct neighbors of $u$
in $D$. Hence $d_G(u)\ge d_J(u)+2=6$, a contradiction.
Hence, according to Lemma~\ref{lem:mop-light}, there is an edge \(au\) in \(J\)
with \(d_J(a)=2\) and \(d_J(u)\le3\).
Let $xuvy$ be the path given by Claim \ref{claim:degree2inJ}, so
 \(d_G(u)=5\),
 \(d_J(u)=3\), and \(u\) has two neighbors in \(D\).

 Let \(p\) be the neighbor of
\(u\) in \(D\) distinct from $x$. Write \(N_G(p)=\{u,z\}\).
The neighbors of \(u\) in \(J\) induce the path \(a,v,z\).
Hence \(vz\in E(J)\),
$
N_G(u)=\{a,v,z,x,p\}$, $d_G(v)=5$ by Claim \ref{claim:degree2inJ}, and $d_G(z)\le5$ by Claim~\ref{eq:mop-ear-degrees}.
Let \[
H=G-\{a,u,x,y,p\}
\] and note that it is
maximal outerplane, with \(vz\) a boundary edge of $H$, and
\[
d_H(v)=2,\qquad 2\le d_H(z)\le3.
\]

By minimality, $H$ has an $r$-dynamic coloring $\varphi$ from $Q$. Let \(t\) be the common neighbor of
\(v,z\) in \(H\) (Figure \ref{fig:mop-configurations}a). Renaming colors, we may assume that
\(\varphi(v)=1\), \(\varphi(z)=2\), and \(\varphi(t)=3\).
If \(d_H(z)=3\), its third neighbor has a color distinct from
\(1,2,3\), which we may take to be \(4\).
Extend the coloring by setting
\[
\varphi(u)=5,\qquad \varphi(a)=4,\qquad
\varphi(x)=3,\qquad \varphi(y)=\varphi(p)=6.
\]
The neighborhoods of \(u,v,z,a\) have, respectively,
\(5,5,d_G(z),4\) distinct colors.
The vertices \(x,y,p\) each see two colors, and every other
vertex retains its neighborhood. Thus the coloring is \(5\)-dynamic, a contradiction.

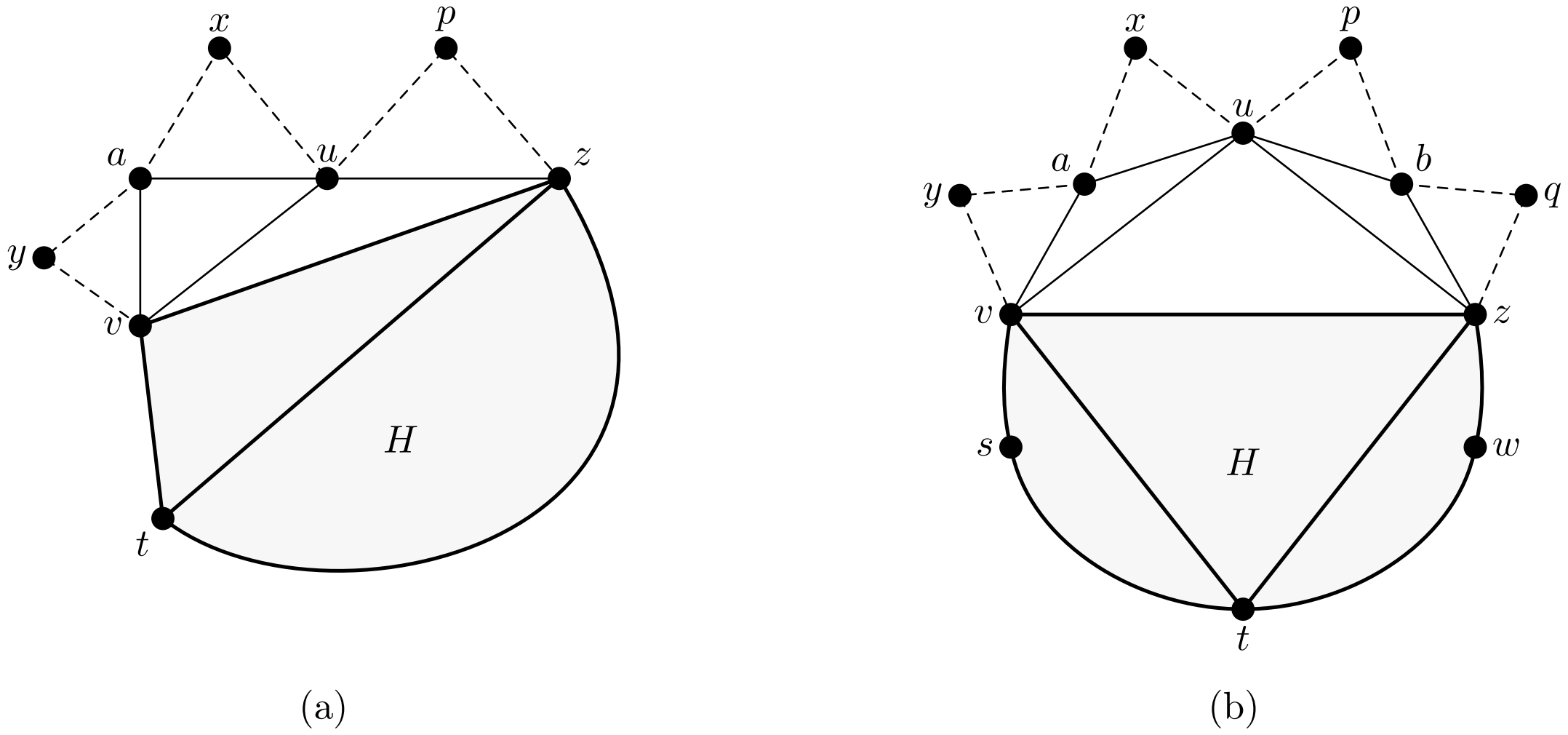
\begin{figure}[htbp]
  \centering
  \tikzset{
    mop vertex/.style={
      circle,fill=black,inner sep=0pt,minimum size=6pt
    },
    mop core/.style={line width=0.5pt},
    mop retained/.style={line width=0.95pt},
    mop removed/.style={
      line width=0.5pt,
      dash pattern=on 2.5pt off 2.2pt
    },
    every label/.style={font=\small,inner sep=1pt}
  }

  \begin{subfigure}[t]{0.48\textwidth}
    \centering
    \phantomsubcaption\label{fig:mop-r5}
    \begin{tikzpicture}[
      x=1.03cm,y=1.03cm,font=\small,
      line cap=round,line join=round
    ]
      \path[use as bounding box]
        (-0.95,-3.05) rectangle (5.0,2.75);

      \coordinate (a) at (0.35,1.15);
      \coordinate (u) at (2.0,1.15);
      \coordinate (z) at (4.05,1.15);
      \coordinate (v) at (0.35,-0.15);
      \coordinate (t) at (0.55,-1.85);
      \coordinate (x) at (1.05,2.30);
      \coordinate (y) at (-0.50,0.45);
      \coordinate (p) at (3.05,2.30);
      \path[fill=black!3]
        (v)--(z)
        .. controls (6.0,-2.0) and (2.0,-3.0) .. (t)--cycle;

      \draw[mop retained] (v)--(z)--(t)--cycle;
      \draw[mop retained]
        (z) .. controls (6.0,-2.0) and (2.0,-3.0) .. (t);

      \draw[mop core]
        (a)--(u)--(z)
        (a)--(v)--(u);

      \draw[mop removed]
        (a)--(x)--(u)
        (a)--(y)--(v)
        (u)--(p)--(z);

      \node at (2.65,-1.15) {$H$};

      \node[mop vertex,label=above left:$a$] at (a) {};
      \node[mop vertex,label=above:$u$] at (u) {};
      \node[mop vertex,label=above right:$z$] at (z) {};
      \node[mop vertex,label=left:$v$] at (v) {};
      \node[mop vertex,label=below left:$t$] at (t) {};
      \node[mop vertex,label=above:$x$] at (x) {};
      \node[mop vertex,label=left:$y$] at (y) {};
      \node[mop vertex,label=above:$p$] at (p) {};
    \end{tikzpicture}
    \par\smallskip
    {\small (\thesubfigure) \(\)}
  \end{subfigure}\hfill
  \begin{subfigure}[t]{0.48\textwidth}
    \centering
    \phantomsubcaption\label{fig:mop-r6}
    \begin{tikzpicture}[
      x=1.03cm,y=1.03cm,font=\small,
      line cap=round,line join=round
    ]
      \path[use as bounding box]
        (-0.95,-3.05) rectangle (5.0,2.75);

      \coordinate (v) at (0.0,-0.05);
      \coordinate (z) at (4.10,-0.05);
      \coordinate (u) at (2.05,1.55);
      \coordinate (a) at (0.65,1.10);
      \coordinate (b) at (3.45,1.10);
      \coordinate (x) at (1.10,2.30);
      \coordinate (y) at (-0.45,1.00);
      \coordinate (p) at (3.00,2.30);
      \coordinate (q) at (4.55,1.00);
      \coordinate (s) at (0.0,-1.22);
      \coordinate (w) at (4.10,-1.22);
      \coordinate (t) at (2.05,-2.65);

      \path[fill=black!3]
        (v)--(z)
        .. controls (4.16,-0.42) and (4.20,-0.82) .. (w)
        .. controls (3.95,-2.05) and (3.00,-2.65) .. (t)
        .. controls (1.10,-2.65) and (0.15,-2.05) .. (s)
        .. controls (-0.10,-0.82) and (-0.06,-0.42) .. (v);

      \draw[mop retained] (v)--(z)--(t)--cycle;
      \draw[mop retained]
        (v) .. controls (-0.06,-0.42) and (-0.10,-0.82) .. (s)
        .. controls (0.15,-2.05) and (1.10,-2.65) .. (t)
        .. controls (3.00,-2.65) and (3.95,-2.05) .. (w)
        .. controls (4.20,-0.82) and (4.16,-0.42) .. (z);

      \draw[mop core]
        (v)--(a)--(u)--(b)--(z)
        (v)--(u)--(z);

      \draw[mop removed]
        (a)--(x)--(u)
        (a)--(y)--(v)
        (u)--(p)--(b)
        (b)--(q)--(z);

      \node at (2.05,-1.35) {$H$};

      \node[mop vertex,label=left:$v$] at (v) {};
      \node[mop vertex,label=right:$z$] at (z) {};
      \node[mop vertex,label=above:$u$] at (u) {};
      \node[mop vertex,label=above left:$a$] at (a) {};
      \node[mop vertex,label=above right:$b$] at (b) {};
      \node[mop vertex,label=above:$x$] at (x) {};
      \node[mop vertex,label=left:$y$] at (y) {};
      \node[mop vertex,label=above:$p$] at (p) {};
      \node[mop vertex,label=right:$q$] at (q) {};
      \node[mop vertex,label=left:$s$] at (s) {};
      \node[mop vertex,label=right:$w$] at (w) {};
      \node[mop vertex,label=below:$t$] at (t) {};
    \end{tikzpicture}
    \par\smallskip
    {\small (\thesubfigure) \(\)}
  \end{subfigure}

  \caption{The configurations for \(r=5\) (left) and \(r=6\) (right).
    Dashed edges are in \(E(G)\setminus E(J)\), thin solid edges are
    in \(E(J)\setminus E(H)\), and thick lines indicate \(H\).}
  \label{fig:mop-configurations}
\end{figure}

If \(r=6\), there is no edge \(au\) in \(J\) with \(d_J(a)=2\) and
\(d_J(u)\le3\), since then \(d_G(u)\le5\), contrary to
Claim \ref{claim:degree2inJ}.
By Lemma~\ref{lem:mop-light}, \(J\) contains a path \(a,u,b\)
with \(d_J(a)=d_J(b)=2\) and \(d_J(u)=4\).
Label the neighbors of \(u\) in their path order as \(a,v,z,b\).
Then \(vz\in E(J)\) and
$
N_J(a)=\{u,v\},\qquad N_J(b)=\{u,z\}.
$
By Claim \ref{claim:degree2inJ}, there are distinct vertices
\(x,y,p,q\in D\) such that
$
N_G(a)=\{u,v,x,y\},
N_G(b)=\{u,z,p,q\},
N_G(x)=\{a,u\},
N_G(y)=\{a,v\},
N_G(p)=\{b,u\},
N_G(q)=\{b,z\}.$
Moreover,
$
N_G(u)=\{a,b,v,z,x,p\},$ and $
d_G(u)=d_G(v)=d_G(z)=6.
$
Let
\[
H=G-\{u,a,b,x,y,p,q\}
\]
and note that $H$
is a maximal outerplane graph, \(vz\) is a boundary edge of \(H\), and
\(d_H(v)=d_H(z)=3\).

By minimality, $H$ has an $r$-dynamic coloring $\varphi$ from $Q$. Let \(vzt\) be the bounded face of
\(H\) incident with \(vz\), and write
\[
N_H(v)=\{z,t,s\},\qquad N_H(z)=\{v,t,w\}.
\]
Renaming colors, we may assume that
\[
\varphi(v)=1,\qquad \varphi(z)=2,\qquad
\varphi(t)=3,\qquad \varphi(s)=4.
\]
The color of \(w\) is distinct from \(1,2,3\), so we may also
assume that \(\varphi(w)\in\{4,5\}\) (Figure~\ref{fig:mop-r6}).
Extend the coloring according to the following table.
\[
\begin{array}{c|ccccccc}
\varphi(w)&\varphi(u)&\varphi(a)&\varphi(b)&
\varphi(x)&\varphi(y)&\varphi(p)&\varphi(q)\\ \hline
4&5&6&7&3&7&4&6\\
5&6&5&7&4&7&3&4
\end{array}
\]
In both rows, the coloring is proper, each of \(u,v,z\) sees
six colors, and each of \(a,b\) sees four colors.
The vertices \(x,y,p,q\) each see two colors.
Every other vertex retains its neighborhood, so the coloring
is \(6\)-dynamic, a contradiction.

\end{proof}

For sharpness, add a universal vertex to a path on \(r\) vertices.
The resulting graph is maximal outerplanar, and its universal vertex
requires \(r\) distinct neighbor colors and a different color for itself.

\section{Planar 3-trees}

A planar 3-tree is a
planar triangulation that can be obtained from a triangle by repeatedly choosing one of
its faces and adding a new vertex inside of it while joining this new vertex to the three
vertices of the face.
Fix a plane embedding and a construction from the outer triangle of
each planar $3$-tree under consideration. When a vertex $u$ is added
inside a face $abc$, we call $u$ the \emph{representative} of the
$K_4$ induced by $\{a,b,c,u\}$ and write $K(u)=abcu$.
When necessary, we indicate the graph by a subscript.
We use the following property of planar $3$-trees
(see Bodlaender~\cite{Bodlaender1998}).
\begin{proposition}\label{prop:G-V3}
Let $G$ be a planar $3$-tree with at least five vertices, and let
$V_3=\{v\in V(G):d_G(v)=3\}$. Then $V_3$ is independent and
$G-V_3$ is a planar $3$-tree, possibly a triangle.
\end{proposition}
We now prove the main theorem of this section.
\begin{theorem}\label{teo:planar3tree}
If $G$ is a planar $3$-tree with at least four vertices and $r$ is
a positive integer, then
\[
\chi_r(G)\le
\begin{cases}
4, & 1\le r\le3,\\
5, & r=4,\\
r+2, & r\in\{5,6\},\\
\left\lfloor 3r/2\right\rfloor, & 7\le r\le9,\\
2r-5, & r\ge10.
\end{cases}
\]
\end{theorem}

\begin{proof}
Every planar $3$-tree has a proper coloring with four colors.
Since every vertex belongs to a $K_4$, this coloring is
$3$-dynamic. Hence we may assume $r\ge4$.
Let $m$ be the corresponding bound in the statement and let
$Q=\{1,\ldots,m\}$. Suppose that $G$ is a counterexample of
minimum order. Hence $|V(G)|\ge m+1$.

\begin{claim}\label{cl:pl3tree-high-neighbor}
Let $x$ be a vertex of degree $3$ in $G$, and write
$N_G(x)=\{p,q,s\}$.
If $d_G(p)\ge r+1$, then both $q$ and $s$ have degree at most
$r$, and their degrees satisfy
\[
d_G(q)+d_G(s)\ge m+4.
\]
\end{claim}
\begin{proof}
Suppose $d_G(p)\ge r+1$, and let $F=G-x$.
By minimality, $F$ has an $r$-dynamic coloring $\varphi$ from $Q$.
Suppose that another neighbor of $x$ has degree at least $r+1$.
By symmetry, we may assume $d_G(q)\ge r+1$.
Both $p$ and $q$ already see at least $r$ colors in $F$.
We assign to $x$ a color outside
$\{\varphi(p),\varphi(q),\varphi(s)\}$ and, when $d_G(s)\le r$,
also outside $\varphi(N_F(s))$.
Since $p$ and $q$ belong to $N_F(s)$, these restrictions exclude
at most $r$ colors. Since $r<m$, such a color exists and extends
$\varphi$ to $G$, a contradiction.
Thus both $q$ and $s$ have degree at most $r$.

Suppose $d_G(q)+d_G(s)\le m+3$.
The triangle $pqs$ belongs to a $K_4$ of $F$; let $t$ be its
fourth vertex. Both $N_F(q)$ and $N_F(s)$ contain $p$ and $t$,
whose colors are distinct. Therefore,
\[
|\varphi(N_F(q))\cup\varphi(N_F(s))|
\le d_G(q)+d_G(s)-4\le m-1.
\]
A color outside this union extends $\varphi$ to $G$, a contradiction.
Hence $d_G(q)+d_G(s)\ge m+4$, proving the claim.
\end{proof}

We use the following consequence of Claim~\ref{cl:pl3tree-high-neighbor}.

\begin{claim}\label{cl:pl3tree-rgeq7-deg6}
If $r \geq 7$, every vertex of degree $3$ with a neighbor of degree at most $6$ has all its neighbors of degree at most $r$.
\end{claim}
\begin{proof}
    By Claim~\ref{cl:pl3tree-high-neighbor}, a vertex of degree $3$ with a neighbor of degree at most 6 and another greater than $r$ would force
    the other two degrees to sum to at
least $m+4$. But, as $r\ge7$, we have $m+4>r+6$, a contradiction.
\end{proof}

Suppose first $4\le r\le8$. Let $a$ be the last representative
in the construction of $G$ with $d_G(a)>3$, and write $K(a)=apqs$.
All its later neighbors have degree $3$, with at most one in
each of the faces $apq$, $aps$, and $aqs$. Thus $4\le d_G(a)\le6$.
Choose a later neighbor $x$ of $a$ so that the sum of the degrees
of its two neighbors other than $a$ is minimum. Relabel $p$, $q$,
and $s$ so that $N_G(x)=\{a,p,q\}$. We will show that
\begin{equation}\label{eq:dG(a),dG(p)dG(q)leqr}
d_G(a),d_G(p),d_G(q)\le r.
\end{equation}
If $r\le5$, then $m+4>2r$, so
Claim~\ref{cl:pl3tree-high-neighbor} gives the required degree bounds.
Suppose now that $r=6$, so $m=8$.
If $d_G(a)\le5$, then $m+4>d_G(a)+r$, and the same claim again
gives the required bounds. Otherwise, $d_G(a)=6$, and each of
the three faces created by $a$ contains a later neighbor of $a$.
Each pair of vertices in $\{p,q,s\}$ has a common later neighbor of $a$.
By Claim~\ref{cl:pl3tree-high-neighbor}, at most one of $p,q,s$
has degree greater than $6$. The choice of $x$ therefore gives
$d_G(p),d_G(q)\le6$.
Finally, for $r\in\{7,8\}$, \eqref{eq:dG(a),dG(p)dG(q)leqr} follows directly from
Claim~\ref{cl:pl3tree-rgeq7-deg6}.
If $a$ were the first representative, then
$|V(G)|=d_G(a)+1\le r+1\le m$, a contradiction.
Hence the triangle $pqs$ belonged to a $K_4$ before $a$ was added;
let $t$ be its fourth vertex.
Let $F=G-x$. By minimality, $F$ has an $r$-dynamic coloring
$\varphi$ from $Q$. Put
$U=\varphi(N_F(p))\cup\varphi(N_F(q))$.
The vertices $a$, $s$, and $t$ are common neighbors of $p$ and $q$ in $F$.
We have $N_F(a)\subseteq N_F(p)\cup N_F(q)$, and $U$ contains
the colors of $a$, $p$, and $q$.
Thus
\[
|U|\le d_G(p)+d_G(q)-5\le2r-5<m.
\]
A color of $Q$ outside $U$ extends $\varphi$ to $G$,
a contradiction.
We may now assume $r\ge9$, and hence $m=2r-5$.
Let $V_3$ be the set of vertices of degree $3$ in $G$, and let
$J=G-V_3$.
By Proposition~\ref{prop:G-V3}, the set $V_3$ is independent and $J$ is a
planar $3$-tree.
Each face of $J$ contains at most one vertex of $V_3$.
Hence $|V(G)|\le3|V(J)|-4$, so $J$ has at least six vertices.

Let $v$ be the last representative in the construction of $J$
with $d_J(v)>3$, and write $K_J(v)=vuwz$.
Let $a_1,\ldots,a_k$ be the neighbors of $v$ added after $v$.
These vertices have degree $3$ in $J$ and are added in distinct
faces among $vuw$, $vuz$, and $vwz$.
Thus $1\le k\le3$ and $d_J(v)=3+k$.
Each $a_i$ has between one and three neighbors in $V_3$, one in
each occupied face created by $a_i$. Thus $4\le d_G(a_i)\le6$.
Suppose now that some $a_i$ has a neighbor $x\in V_3$ adjacent to $v$.
Put $a=a_i$, and let $q$ be the third neighbor of $x$.
Thus $q\in\{u,w,z\}$.
Choose $a$ and $x$ among all such choices so that
$|N_G(v)\cap N_G(q)|$ is maximum.
Let $F=G-x$. By minimality, $F$ has an $r$-dynamic coloring
$\phi$ from $Q$. Put
\[
U=\phi(N_F(v))\cup\phi(N_F(q)).
\]
By Claim~\ref{cl:pl3tree-rgeq7-deg6}, both $v$ and $q$ have
degree at most $r$.
The vertex $a$ and the two vertices of $\{u,w,z\}\setminus\{q\}$
are common neighbors of $v$ and $q$ in $J$, and hence in $F$.
Moreover,
\[
|U|\le d_G(v)+d_G(q)-2-|N_F(v)\cap N_F(q)|.
\]
We also have $N_F(a)\subseteq N_F(v)\cup N_F(q)$.
Thus a color of $Q$ outside $U$ is new in the neighborhoods of
$a$, $v$, and $q$, and extends $\phi$ to $G$.
Hence $|U|=m$.

If $k=1$, then $d_G(v)\le8$, since $v$ has degree $4$ in $J$
and each of its four incident faces contains at most one vertex
of $V_3$. Therefore,
$
|U|\le8+r-5=r+3<2r-5=m,
$
a contradiction (Figure~\ref{fig:pl3tree-k1}).
If $k=3$, then two of $a_1,a_2,a_3$ are adjacent to $q$.
Together with the two vertices of $\{u,w,z\}\setminus\{q\}$,
they give four common neighbors of $v$ and $q$ in $J$. Thus
$
|U|\le2r-6<m,
$
a contradiction (Figure~\ref{fig:pl3tree-k3}).

Hence we may assume $k=2$. Let $b$ be the vertex in
$\{a_1,a_2\}\setminus\{a\}$. Relabel $u$, $w$, and $z$ so that
$
N_J(a)=\{v,u,w\},N_J(b)=\{v,u,z\}.
$
Since $|N_F(v)\cap N_F(q)|\ge3$, we have
$
2r-5=m=|U|\le d_G(v)+r-5,
$
so $d_G(v)\ge r\ge9$.
Since $d_J(v)=5$, at least four of the five faces of $J$
incident with $v$ contain vertices of $V_3$.
Hence at least one of the faces $vau$ and $vbu$ contains a
vertex $y\in V_3$.

The vertices $a$, $b$, $w$, and $z$ are common neighbors of
$v$ and $u$ in $J$.
Together with $y$, they give five common neighbors in $G$.
By the choice of $a$ and $x$,
$
|N_G(v)\cap N_G(q)|\ge |N_G(v)\cap N_G(u)|\ge5.
$
Removing $x$ deletes exactly one common neighbor of $v$ and $q$.
Hence $|N_F(v)\cap N_F(q)|\ge4$, and
$
|U|\le2r-6<m,
$
a contradiction (Figure~\ref{fig:pl3tree-k2}).

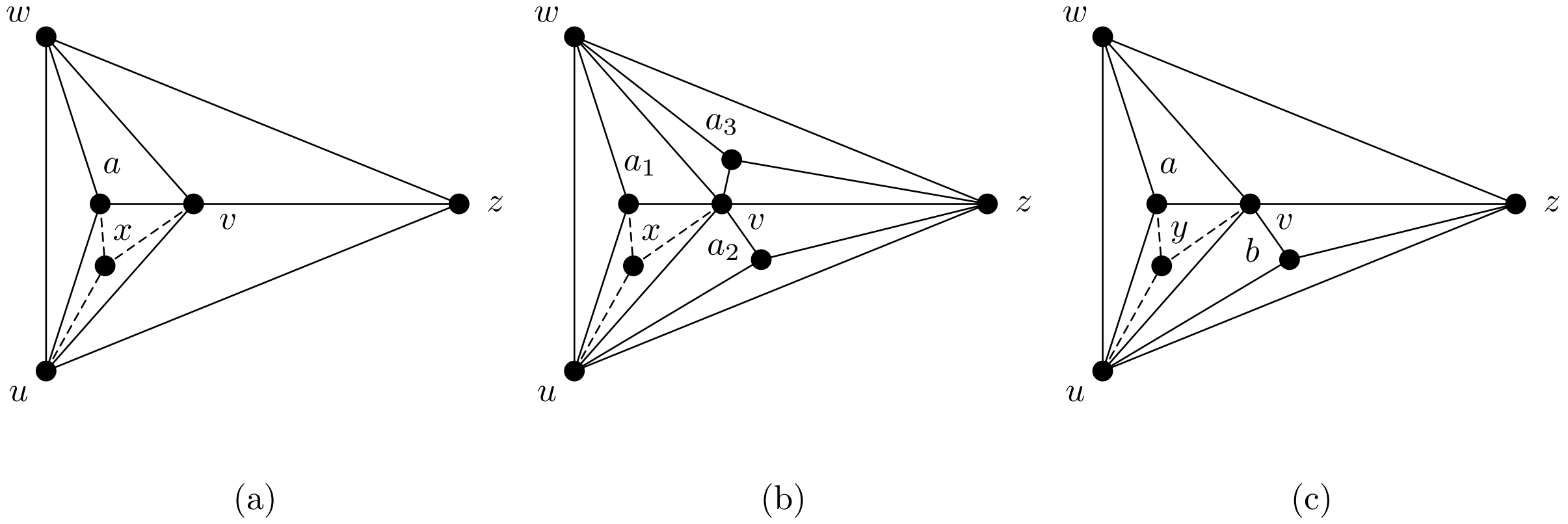
\begin{figure}[htbp]
  \centering
  \begin{subfigure}[b]{0.325\textwidth}
    \centering
\begin{tikzpicture}[
  line width=0.5pt, line cap=round, line join=round,
  vertex/.style={circle,fill=black,inner sep=0pt,minimum size=6pt},
  vertexlabel/.style={font=\small,inner sep=0pt},
  removed/.style={dash pattern=on 2.4pt off 1.8pt}
]
  \path[use as bounding box] (-2.55,-2.1) rectangle (2.6,2.1);
  \coordinate (Cu) at (-2.1,-1.7);
  \coordinate (Cw) at (-2.1,1.7);
  \coordinate (Cz) at (2.1,0);
  \coordinate (Cv) at (-0.6,0);
  \coordinate (Ca) at (-1.55,0);
  \coordinate (Cx) at (-1.5,-0.63);
  \draw (Ca) -- (Cu);
  \draw (Ca) -- (Cv);
  \draw (Ca) -- (Cw);
  \draw (Cu) -- (Cv);
  \draw (Cu) -- (Cw);
  \draw (Cu) -- (Cz);
  \draw (Cv) -- (Cw);
  \draw (Cv) -- (Cz);
  \draw (Cw) -- (Cz);
  \draw[removed] (Ca) -- (Cx);
  \draw[removed] (Cu) -- (Cx);
  \draw[removed] (Cv) -- (Cx);
  \node[vertex] at (Cu) {};
  \node[vertex] at (Cw) {};
  \node[vertex] at (Cz) {};
  \node[vertex] at (Cv) {};
  \node[vertex] at (Ca) {};
  \node[vertex] at (Cx) {};
  \node[vertexlabel] at ([shift={(-0.28,-0.23)}]Cu) {$u$};
  \node[vertexlabel] at ([shift={(-0.28,0.23)}]Cw) {$w$};
  \node[vertexlabel] at ([shift={(0.37,0)}]Cz) {$z$};
  \node[vertexlabel] at ([shift={(0.35,-0.18)}]Cv) {$v$};
  \node[vertexlabel] at ([shift={(0.12,0.39)}]Ca) {$a$};
  \node[vertexlabel] at ([shift={(0.18,0.34)}]Cx) {$x$};
\end{tikzpicture}
    \phantomsubcaption
    \label{fig:pl3tree-k1}
    \par\smallskip{\small(\alph{subfigure})\par}
  \end{subfigure}
  \hfill
  \begin{subfigure}[b]{0.325\textwidth}
    \centering
\begin{tikzpicture}[
  line width=0.5pt, line cap=round, line join=round,
  vertex/.style={circle,fill=black,inner sep=0pt,minimum size=6pt},
  vertexlabel/.style={font=\small,inner sep=0pt},
  removed/.style={dash pattern=on 2.4pt off 1.8pt}
]
  \path[use as bounding box] (-2.55,-2.1) rectangle (2.6,2.1);
  \coordinate (Cu) at (-2.1,-1.7);
  \coordinate (Cw) at (-2.1,1.7);
  \coordinate (Cz) at (2.1,0);
  \coordinate (Cv) at (-0.6,0);
  \coordinate (Ca1) at (-1.55,0);
  \coordinate (Ca2) at (-0.2,-0.567);
  \coordinate (Ca3) at (-0.5,0.45);
  \coordinate (Cx) at (-1.5,-0.63);
  \draw (Ca1) -- (Cu);
  \draw (Ca1) -- (Cv);
  \draw (Ca1) -- (Cw);
  \draw (Ca2) -- (Cu);
  \draw (Ca2) -- (Cv);
  \draw (Ca2) -- (Cz);
  \draw (Ca3) -- (Cv);
  \draw (Ca3) -- (Cw);
  \draw (Ca3) -- (Cz);
  \draw (Cu) -- (Cv);
  \draw (Cu) -- (Cw);
  \draw (Cu) -- (Cz);
  \draw (Cv) -- (Cw);
  \draw (Cv) -- (Cz);
  \draw (Cw) -- (Cz);
  \draw[removed] (Ca1) -- (Cx);
  \draw[removed] (Cu) -- (Cx);
  \draw[removed] (Cv) -- (Cx);
  \node[vertex] at (Cu) {};
  \node[vertex] at (Cw) {};
  \node[vertex] at (Cz) {};
  \node[vertex] at (Cv) {};
  \node[vertex] at (Ca1) {};
  \node[vertex] at (Ca2) {};
  \node[vertex] at (Ca3) {};
  \node[vertex] at (Cx) {};
  \node[vertexlabel] at ([shift={(-0.28,-0.23)}]Cu) {$u$};
  \node[vertexlabel] at ([shift={(-0.28,0.23)}]Cw) {$w$};
  \node[vertexlabel] at ([shift={(0.37,0)}]Cz) {$z$};
  \node[vertexlabel] at ([shift={(0.35,-0.18)}]Cv) {$v$};
  \node[vertexlabel] at ([shift={(0.12,0.39)}]Ca1) {$a_1$};
  \node[vertexlabel] at ([shift={(-0.38,0.1)}]Ca2) {$a_2$};
  \node[vertexlabel] at ([shift={(-0.1,0.36)}]Ca3) {$a_3$};
  \node[vertexlabel] at ([shift={(0.18,0.34)}]Cx) {$x$};
\end{tikzpicture}
    \phantomsubcaption
    \label{fig:pl3tree-k3}
    \par\smallskip{\small(\alph{subfigure})\par}
  \end{subfigure}
  \hfill
  \begin{subfigure}[b]{0.325\textwidth}
    \centering
\begin{tikzpicture}[
  line width=0.5pt, line cap=round, line join=round,
  vertex/.style={circle,fill=black,inner sep=0pt,minimum size=6pt},
  vertexlabel/.style={font=\small,inner sep=0pt},
  removed/.style={dash pattern=on 2.4pt off 1.8pt}
]
  \path[use as bounding box] (-2.55,-2.1) rectangle (2.6,2.1);
  \coordinate (Cu) at (-2.1,-1.7);
  \coordinate (Cw) at (-2.1,1.7);
  \coordinate (Cz) at (2.1,0);
  \coordinate (Cv) at (-0.6,0);
  \coordinate (Ca) at (-1.55,0);
  \coordinate (Cb) at (-0.2,-0.567);
  \coordinate (Cy) at (-1.5,-0.63);
  \draw (Ca) -- (Cu);
  \draw (Ca) -- (Cv);
  \draw (Ca) -- (Cw);
  \draw (Cb) -- (Cu);
  \draw (Cb) -- (Cv);
  \draw (Cb) -- (Cz);
  \draw (Cu) -- (Cv);
  \draw (Cu) -- (Cw);
  \draw (Cu) -- (Cz);
  \draw (Cv) -- (Cw);
  \draw (Cv) -- (Cz);
  \draw (Cw) -- (Cz);
  \draw[removed] (Ca) -- (Cy);
  \draw[removed] (Cu) -- (Cy);
  \draw[removed] (Cv) -- (Cy);
  \node[vertex] at (Cu) {};
  \node[vertex] at (Cw) {};
  \node[vertex] at (Cz) {};
  \node[vertex] at (Cv) {};
  \node[vertex] at (Ca) {};
  \node[vertex] at (Cb) {};
  \node[vertex] at (Cy) {};
  \node[vertexlabel] at ([shift={(-0.28,-0.23)}]Cu) {$u$};
  \node[vertexlabel] at ([shift={(-0.28,0.23)}]Cw) {$w$};
  \node[vertexlabel] at ([shift={(0.37,0)}]Cz) {$z$};
  \node[vertexlabel] at ([shift={(0.35,-0.18)}]Cv) {$v$};
  \node[vertexlabel] at ([shift={(0.12,0.39)}]Ca) {$a$};
  \node[vertexlabel] at ([shift={(-0.38,0.1)}]Cb) {$b$};
  \node[vertexlabel] at ([shift={(0.18,0.34)}]Cy) {$y$};
\end{tikzpicture}
    \phantomsubcaption
    \label{fig:pl3tree-k2}
    \par\smallskip{\small(\alph{subfigure})\par}
  \end{subfigure}
  \caption{Situations in the proof of Theorem~\ref{teo:planar3tree}.
  (a) $k=1$ and $q=u$.
  (b) $k=3$, $q=u$, and $a=a_1$.
  (c) $k=2$ and $y\in V_3$ lies in the face $vau$.
  Solid edges belong to $J$; dashed edges are incident with vertices of $V_3$.
  Only the indicated vertices of $V_3$ are shown.}
  \label{fig:pl3tree-configurations}
\end{figure}
We may therefore assume that no neighbor of any $a_i$ in $V_3$
is adjacent to $v$. Each $a_i$ has exactly one neighbor in $V_3$,
in the face opposite $v$.
If $v$ were the first representative of $J$, then $|V(J)|=4+k$.
For each $a_i$, the two faces created by $a_i$ and incident with $v$
contain no vertices of $V_3$. Thus at most four of the $4+2k$ faces of $J$
contain vertices of $V_3$, and
$|V(G)|\le(4+k)+4=8+k\le11<m$,
a contradiction.

Set $a=a_1$ and name the neighbors of $v$ so that
$K_J(v)=vpqt$ and $a$ was added in $vpq$.
Its unique neighbor $x\in V_3$ satisfies $N_G(x)=\{a,p,q\}$.
Since $v$ is not the first representative, the triangle $pqt$
belonged to a $K_4$ before $v$ was added; let $w$ be its fourth
vertex. Let $F=G-x$.
By minimality, $F$ has an $r$-dynamic coloring
$\phi$ from $Q$. Put
\[
U=\phi(N_F(p))\cup\phi(N_F(q)).
\]
By Claim~\ref{cl:pl3tree-rgeq7-deg6}, both $p$ and $q$ have
degree at most $r$.
The vertices $a$, $v$, $t$, and $w$ are common neighbors
of $p$ and $q$ in $F$. Therefore,
\[
|U|\le d_G(p)+d_G(q)-2-|N_F(p)\cap N_F(q)|\le2r-6<m.
\]
Since $N_F(a)=\{v,p,q\}\subseteq N_F(p)\cup N_F(q)$,
a color of $Q$ outside $U$ extends $\phi$ to $G$,
contradicting the choice of $G$.
\end{proof}

The bounds in Theorem~\ref{teo:planar3tree} are sharp for
$r\in\{1,\ldots,7,9\}$. The graph $K_4$ attains the bound for
$1\le r\le3$. For the remaining values, we use the following
construction.

Let $r$ be an integer with $r\ge4$, and put $t=\lfloor(r-3)/2\rfloor$.
For odd $r$, let $\ell_{pq}=\ell_{ps}=\ell_{qs}=t$.
For even $r$, let $\ell_{pq}=t+1$ and
$\ell_{ps}=\ell_{qs}=t$.
Start with a $K_4$ on $\{a,p,q,s\}$.
For each edge $uv$ of the triangle $pqs$, put $x_0^{uv}=a$ and
successively insert $x_i^{uv}$ into the face $uvx_{i-1}^{uv}$,
for $1\le i\le\ell_{uv}$.
These insertions produce a planar $3$-tree $G_r$ with
\[
|V(G_r)|=4+\ell_{pq}+\ell_{ps}+\ell_{qs}
=\left\lfloor\frac{3r-1}{2}\right\rfloor.
\]

The vertices $p$, $q$, and $s$ have degree at most $r$. Indeed,
$d_{G_r}(p)=3+\ell_{pq}+\ell_{ps}\le r$, and similarly for $q$ and $s$.
Every vertex outside $\{p,q,s\}$ has at least two neighbors in
this triangle. Hence any two nonadjacent vertices have a
common neighbor in $\{p,q,s\}$.
In an $r$-dynamic coloring, the neighbors of each of $p$, $q$, and $s$
have distinct colors. Thus all vertices of $G_r$ receive
distinct colors, and
\[
\chi_r(G_r)=|V(G_r)|
=\left\lfloor\frac{3r-1}{2}\right\rfloor.
\]
For $r\in\{4,5,6,7,9\}$, these values are $5,7,8,10,13$,
respectively, and attain the corresponding upper bounds.

For $r=8$ and $r=10$, the construction gives
$\chi_8(G_8)=11$ and $\chi_{10}(G_{10})=14$,
one color below the upper bounds $12$ and $15$, respectively.
For $r\ge11$, the difference between the upper bound $2r-5$
and the number of colors required by $G_r$ is
$\lfloor r/2\rfloor-4$.

\section{Eulerian triangulations}

An Eulerian triangulation is a planar triangulation in which every
vertex has even degree. If $G\ne K_3$ is an Eulerian triangulation,
then $\delta(G)\ge4$. Also, $\chi_r(K_3)=3$ for every $r\ge1$.

For $n\ge4$, the double wheel $DW_n$ is obtained from a cycle $C_n$
by adding two nonadjacent vertices, each adjacent to every vertex of
$C_n$. Thus $DW_n$ is Eulerian if and only if $n$ is even, and
$DW_4$ is the octahedron.

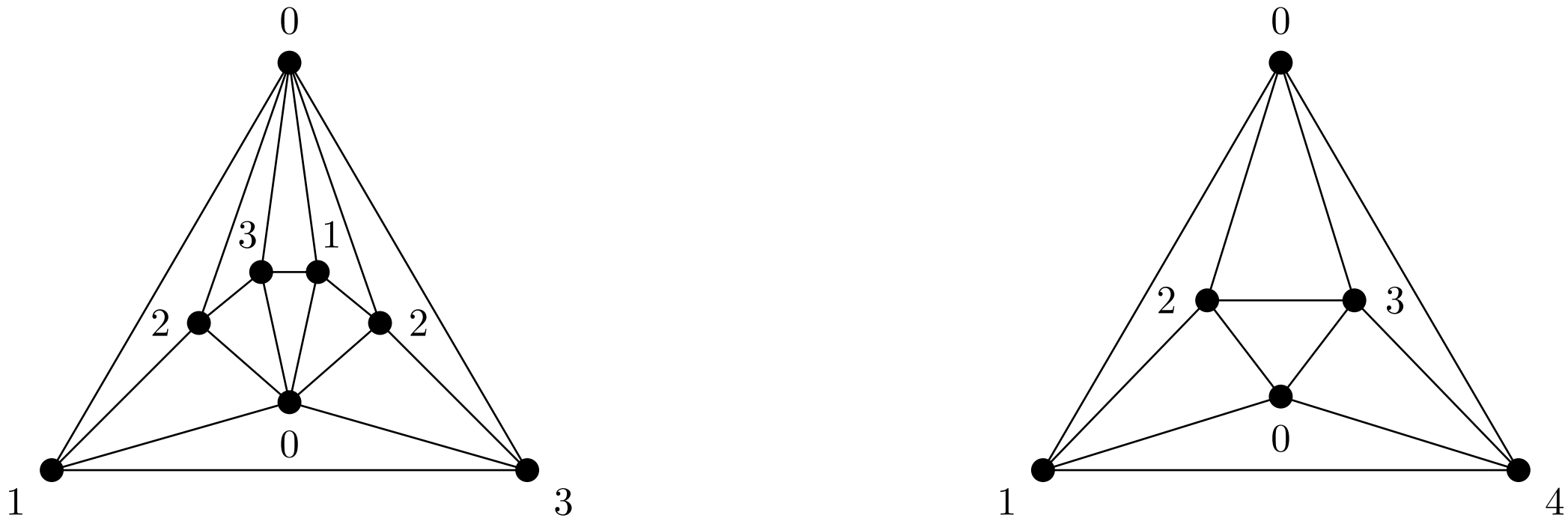
\begin{figure}[H]
    \begin{subfigure}{0.45\textwidth}
      \centering
      
      \begin{tikzpicture}[
  line width=0.5pt, line cap=round, line join=round,
  vertex/.style={circle,fill=black,inner sep=0pt,minimum size=6pt},
  colorlabel/.style={font=\small,inner sep=0pt}
]
  \path[use as bounding box] (-2.6,-1.65) rectangle (2.6,2.9);
  \coordinate (V_0) at (-2.1,-1.2);
  \coordinate (V_1) at (0,2.4);
  \coordinate (V_2) at (0.25,0.55);
  \coordinate (V_3) at (-0.8,0.1);
  \coordinate (V_4) at (0,-0.6);
  \coordinate (V_5) at (-0.25,0.55);
  \coordinate (V_6) at (2.1,-1.2);
  \coordinate (V_7) at (0.8,0.1);
  \draw (V_0) -- (V_1);
  \draw (V_0) -- (V_3);
  \draw (V_0) -- (V_4);
  \draw (V_0) -- (V_6);
  \draw (V_1) -- (V_2);
  \draw (V_1) -- (V_3);
  \draw (V_1) -- (V_5);
  \draw (V_1) -- (V_6);
  \draw (V_1) -- (V_7);
  \draw (V_2) -- (V_4);
  \draw (V_2) -- (V_5);
  \draw (V_2) -- (V_7);
  \draw (V_3) -- (V_4);
  \draw (V_3) -- (V_5);
  \draw (V_4) -- (V_5);
  \draw (V_4) -- (V_6);
  \draw (V_4) -- (V_7);
  \draw (V_6) -- (V_7);
  \node[vertex] at (V_0) {};
  \node[vertex] at (V_1) {};
  \node[vertex] at (V_2) {};
  \node[vertex] at (V_3) {};
  \node[vertex] at (V_4) {};
  \node[vertex] at (V_5) {};
  \node[vertex] at (V_6) {};
  \node[vertex] at (V_7) {};
  \node[colorlabel] at ([shift={(-0.32,-0.28)}]V_0) {$1$};
  \node[colorlabel] at ([shift={(0,0.37)}]V_1) {$0$};
  \node[colorlabel] at ([shift={(0.12,0.33)}]V_2) {$1$};
  \node[colorlabel] at ([shift={(-0.34,0)}]V_3) {$2$};
  \node[colorlabel] at ([shift={(0,-0.37)}]V_4) {$0$};
  \node[colorlabel] at ([shift={(-0.12,0.33)}]V_5) {$3$};
  \node[colorlabel] at ([shift={(0.32,-0.28)}]V_6) {$3$};
  \node[colorlabel] at ([shift={(0.34,0)}]V_7) {$2$};
\end{tikzpicture}
      \caption{$DW_6$.}
      \label{fig:pet-r3-counterexample-4}
    \end{subfigure}
    \hfill
    \begin{subfigure}{0.45\textwidth}
      \centering
      
      \begin{tikzpicture}[
  line width=0.5pt, line cap=round, line join=round,
  vertex/.style={circle,fill=black,inner sep=0pt,minimum size=6pt},
  colorlabel/.style={font=\small,inner sep=0pt}
]
  \path[use as bounding box] (-2.6,-1.65) rectangle (2.6,2.9);
  \coordinate (V_1) at (0,2.4);
  \coordinate (V_3) at (-0.65,0.3);
  \coordinate (V_4) at (0,-0.55);
  \coordinate (V_5) at (0.65,0.3);
  \coordinate (V_6) at (-2.1,-1.2);
  \coordinate (V_7) at (2.1,-1.2);
  \draw (V_1) -- (V_3);
  \draw (V_1) -- (V_5);
  \draw (V_1) -- (V_6);
  \draw (V_1) -- (V_7);
  \draw (V_3) -- (V_4);
  \draw (V_3) -- (V_5);
  \draw (V_3) -- (V_6);
  \draw (V_4) -- (V_5);
  \draw (V_4) -- (V_6);
  \draw (V_4) -- (V_7);
  \draw (V_5) -- (V_7);
  \draw (V_6) -- (V_7);
  \node[vertex] at (V_1) {};
  \node[vertex] at (V_3) {};
  \node[vertex] at (V_4) {};
  \node[vertex] at (V_5) {};
  \node[vertex] at (V_6) {};
  \node[vertex] at (V_7) {};
  \node[colorlabel] at ([shift={(0,0.37)}]V_1) {$0$};
  \node[colorlabel] at ([shift={(-0.36,0)}]V_3) {$2$};
  \node[colorlabel] at ([shift={(0,-0.37)}]V_4) {$0$};
  \node[colorlabel] at ([shift={(0.36,0)}]V_5) {$3$};
  \node[colorlabel] at ([shift={(-0.32,-0.28)}]V_6) {$1$};
  \node[colorlabel] at ([shift={(0.32,-0.28)}]V_7) {$4$};
\end{tikzpicture}
      \caption{$DW_4$.}
      \label{fig:pet-r3-counterexample-5}
    \end{subfigure}
    \caption{$3$-dynamic colorings of double wheels. The numbers indicate vertex colors.}
  \end{figure}

\begin{theorem}\label{teo:eulerian-r2}
Let $G$ be an Eulerian triangulation. Then
$\chi_1(G)=\chi_2(G)=3$. If $G\ne K_3$, then
$4\le\chi_3(G)\le5$, and both bounds are attained by infinitely
many graphs.
\end{theorem}
\begin{proof}
Every Eulerian triangulation is $3$-colorable~\cite{tsai2011new}.
Since every vertex belongs to a triangle, every proper coloring of
$G$ is $2$-dynamic. Hence $\chi_1(G)=\chi_2(G)=3$.

Suppose now that $G\ne K_3$. In any proper $3$-coloring of $G$,
the neighborhood of every vertex uses only two colors. Since
$\delta(G)\ge4$, such a coloring is not $3$-dynamic. Thus
$\chi_3(G)\ge4$. The upper bound follows from the theorem of
Asayama et al.~\cite{ASAYAMA20182988} that every planar
triangulation has a $3$-dynamic $5$-coloring
(see also Borodin~\cite{Borodin1979}, whose theorem gives an
acyclic $5$-coloring, that is, a proper coloring in which every
cycle uses at least three colors; such a coloring is $3$-dynamic
on $G$ because the neighborhood of every vertex contains a cycle).

Let $k$ be a positive integer. Repeat the colors $1,2,3$ along the cycle of $DW_{6k}$
and give color $0$ to its two other vertices. This coloring is
$3$-dynamic, so $\chi_3(DW_{6k})=4$.

We now show that $\chi_3(DW_{6k-2})=5$. Suppose that $DW_{6k-2}$
has a $3$-dynamic coloring with four colors, and let $a,b$ be its
two vertices outside the cycle. If $a,b$ have different colors,
then the cycle uses at most two colors, contradicting the condition
at $a$. Hence $a,b$ have the same color. Every three consecutive
vertices of the cycle must then have different colors. The colors
therefore repeat every three vertices, which is impossible since
$3\nmid(6k-2)$.
Figure~\ref{fig:pet-r3-counterexample-4} and
Figure~\ref{fig:pet-r3-counterexample-5} show the first member of
each family.
\end{proof}

We consider operation $\mathcal A$, which was first introduced by
Batagelj~\cite{Batagelj1984}. Given a facial triangle
$uvw$, we add a triangle $xyz$ inside $uvw$ and the edges
$uy,uz,vx,vz,wx,wy$. Thus the six vertices induce an octahedron.
A recursive Eulerian triangulation is either $K_3$ or a triangulation
obtained from the octahedron by a sequence of applications of
$\mathcal A$. This is the class considered by Botler, Fernandes,
and Guti\'errez~\cite{BotlerFernandesGutierrez2024}.

\begin{figure}[H]
  \centering
  
  \begin{tikzpicture}[
  line width=0.5pt, line cap=round, line join=round,
  vertex/.style={circle,fill=black,inner sep=0pt,minimum size=6pt},
  colorlabel/.style={font=\small,inner sep=0pt}
]
  \path[use as bounding box] (-5.55,-3.75) rectangle (5.55,3.75);
  \coordinate (V_0) at (-5.1,-3.4);
  \coordinate (V_1) at (-5.1,3.4);
  \coordinate (V_2) at (5.1,0);
  \coordinate (V_3) at (-2.5,0);
  \coordinate (V_4) at (-0.8,-1.5);
  \coordinate (V_5) at (-0.8,1.5);
  \coordinate (V_6) at (-4.7,0);
  \coordinate (V_7) at (-3.9,-0.85);
  \coordinate (V_8) at (-3.9,0.85);
  \coordinate (V_9) at (1.6,0);
  \coordinate (V_10) at (2.5,-0.22);
  \coordinate (V_11) at (2.5,0.22);
  \coordinate (V_12) at (-0.368,0);
  \coordinate (V_13) at (0.15,0.39);
  \coordinate (V_14) at (0.15,-0.39);
  \draw (V_0) -- (V_1);
  \draw (V_0) -- (V_2);
  \draw (V_0) -- (V_3);
  \draw (V_0) -- (V_4);
  \draw (V_0) -- (V_6);
  \draw (V_0) -- (V_7);
  \draw (V_1) -- (V_2);
  \draw (V_1) -- (V_3);
  \draw (V_1) -- (V_5);
  \draw (V_1) -- (V_6);
  \draw (V_1) -- (V_8);
  \draw (V_2) -- (V_4);
  \draw (V_2) -- (V_5);
  \draw (V_2) -- (V_10);
  \draw (V_2) -- (V_11);
  \draw (V_3) -- (V_4);
  \draw (V_3) -- (V_5);
  \draw (V_3) -- (V_7);
  \draw (V_3) -- (V_8);
  \draw (V_4) -- (V_5);
  \draw (V_4) -- (V_9);
  \draw (V_4) -- (V_10);
  \draw (V_4) -- (V_12);
  \draw (V_4) -- (V_14);
  \draw (V_5) -- (V_9);
  \draw (V_5) -- (V_11);
  \draw (V_5) -- (V_12);
  \draw (V_5) -- (V_13);
  \draw (V_6) -- (V_7);
  \draw (V_6) -- (V_8);
  \draw (V_7) -- (V_8);
  \draw (V_9) -- (V_10);
  \draw (V_9) -- (V_11);
  \draw (V_9) -- (V_13);
  \draw (V_9) -- (V_14);
  \draw (V_10) -- (V_11);
  \draw (V_12) -- (V_13);
  \draw (V_12) -- (V_14);
  \draw (V_13) -- (V_14);
  \node[vertex] at (V_0) {};
  \node[vertex] at (V_1) {};
  \node[vertex] at (V_2) {};
  \node[vertex] at (V_3) {};
  \node[vertex] at (V_4) {};
  \node[vertex] at (V_5) {};
  \node[vertex] at (V_6) {};
  \node[vertex] at (V_7) {};
  \node[vertex] at (V_8) {};
  \node[vertex] at (V_9) {};
  \node[vertex] at (V_10) {};
  \node[vertex] at (V_11) {};
  \node[vertex] at (V_12) {};
  \node[vertex] at (V_13) {};
  \node[vertex] at (V_14) {};
  \node[colorlabel] at ([shift={(-0.3,-0.22)}]V_0) {$1$};
  \node[colorlabel] at ([shift={(-0.3,0.22)}]V_1) {$2$};
  \node[colorlabel] at ([shift={(0.36,0)}]V_2) {$3$};
  \node[colorlabel] at ([shift={(0.36,0)}]V_3) {$4$};
  \node[colorlabel] at ([shift={(-0.18,-0.33)}]V_4) {$6$};
  \node[colorlabel] at ([shift={(-0.18,0.33)}]V_5) {$5$};
  \node[colorlabel] at ([shift={(0.39,0)}]V_6) {$6$};
  \node[colorlabel] at ([shift={(0,-0.37)}]V_7) {$5$};
  \node[colorlabel] at ([shift={(0,0.37)}]V_8) {$3$};
  \node[colorlabel] at ([shift={(0,0.36)}]V_9) {$1$};
  \node[colorlabel] at ([shift={(-0.22,-0.32)}]V_10) {$4$};
  \node[colorlabel] at ([shift={(-0.22,0.32)}]V_11) {$2$};
  \node[colorlabel] at ([shift={(-0.3,0)}]V_12) {$2$};
  \node[colorlabel] at ([shift={(0,0.34)}]V_13) {$3$};
  \node[colorlabel] at ([shift={(0,-0.34)}]V_14) {$4$};
\end{tikzpicture}
  \caption{A $4$-dynamic $6$-coloring of a recursive Eulerian triangulation. The numbers indicate vertex colors.}
  \label{fig:eulerian-r4opA}
\end{figure}
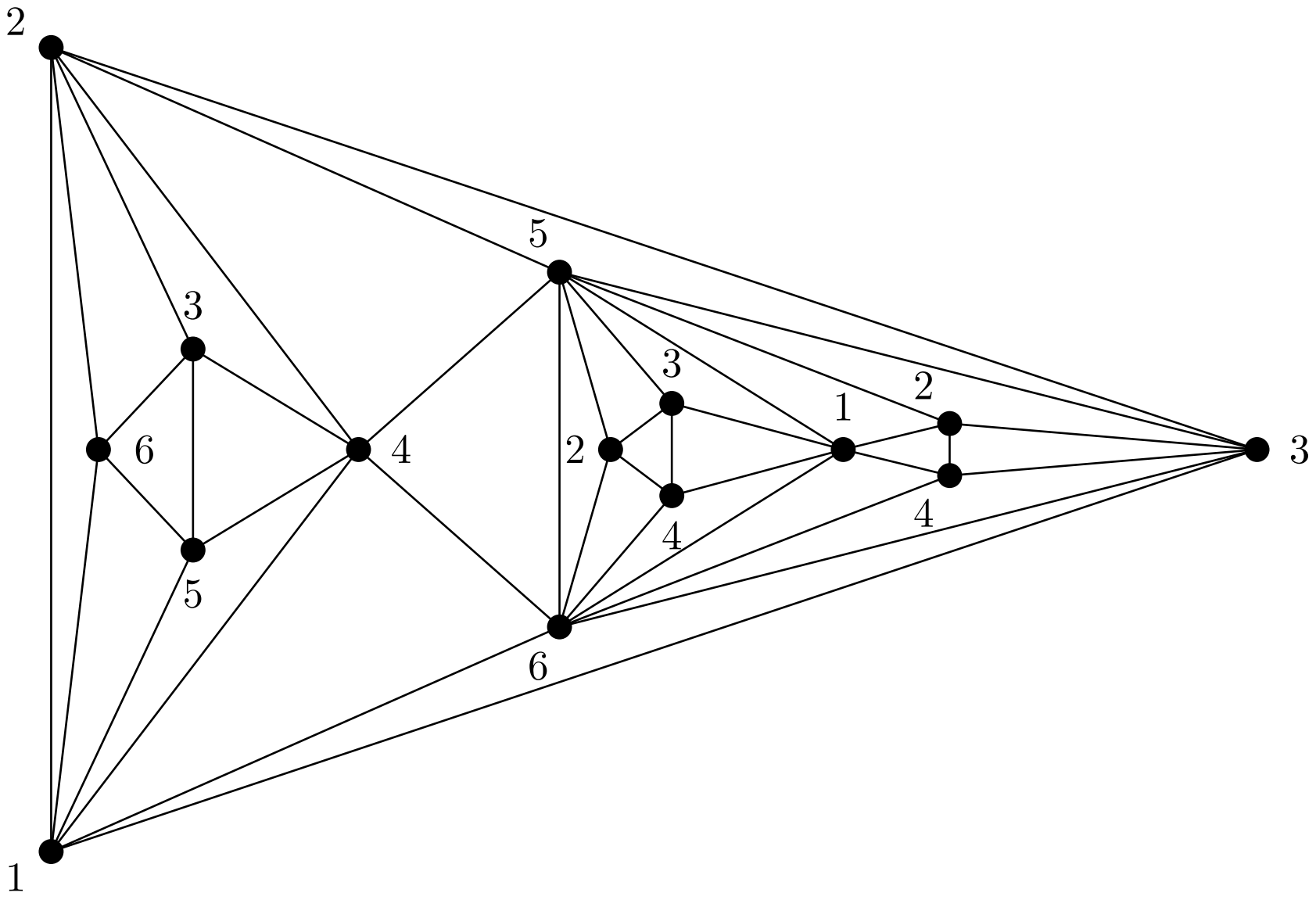

\begin{theorem}\label{teo:eulerian-r4p1}
\label{teo:eulerian-Ar}
Let $G$ be a recursive Eulerian triangulation with at least six
vertices. Then $\chi_4(G)=\chi_5(G)=6$, and for every integer
$r\ge6$,
\[
\chi_r(G)\le
\begin{cases}
2r-2,&\text{if $r$ is even},\\
2r,&\text{if $r$ is odd}.
\end{cases}
\]
\end{theorem}
\begin{proof}
By Botler, Fernandes, and Guti\'errez~\cite[Lemma~12]{BotlerFernandesGutierrez2024},
we have $\chi_5(G)\le6$. Since $\chi_4(G)\le\chi_5(G)$, it suffices
to show that $\chi_4(G)\ge6$ to obtain the two equalities.
Choose vertices $u,v,w,x,y,z$ that induce an octahedron, with
$d_G(x)=d_G(y)=d_G(z)=4$. If $G$ is the octahedron, then any
facial triangle can serve as $xyz$; otherwise, take the last
triangle added in its construction. Every two of these six vertices
are adjacent or have a common neighbor in $\{x,y,z\}$. Thus every
$4$-dynamic coloring gives them different colors.
See Figure~\ref{fig:eulerian-r4opA}.

Suppose now that $r\ge6$.
It suffices to prove the bound when $r$ is even, since the bound
for odd $r$ then follows from
$\chi_r(G)\le\chi_{r+1}(G)\le2r$.
Let $Q=\{1,\ldots,2r-2\}$. We proceed by induction on $|V(G)|$.
If $G$ is the octahedron, then giving different colors to its six
vertices suffices. Suppose now that $|V(G)|\ge9$. Let $xyz$ be the last
triangle added in the construction of $G$, and let $uvw$ be the
face in which it was added. We may assume that $ux,vy,wz$ are
not edges. Put $H=G-\{x,y,z\}$. By induction, $H$ has an
$r$-dynamic coloring $\varphi$ from $Q$.

Put $C=\{\varphi(u),\varphi(v),\varphi(w)\}$. For each
$t\in\{u,v,w\}$, let
\[
F_t=
\begin{cases}
C\cup\varphi(N_H(t)),&\text{if $d_H(t)<r$},\\
C,&\text{if $d_H(t)\ge r$}.
\end{cases}
\]
If $d_H(t)<r$, then $d_H(t)\le r-2$, since every degree in $H$
is even. Thus $|F_t|\le d_H(t)+1\le r-1$. This bound also holds
when $d_H(t)\ge r$, since $|C|=3$. As every $F_t$ contains $C$,
we obtain
\[
|F_u\cup F_v|\le |F_u|+|F_v|-|C|\le2r-5.
\]
The same bound holds for $F_u\cup F_w$ and $F_v\cup F_w$.
Choose distinct colors
$\alpha\in Q\setminus(F_v\cup F_w)$,
$\beta\in Q\setminus(F_u\cup F_w)$, and
$\gamma\in Q\setminus(F_u\cup F_v)$.
Such a choice is possible since each of the three sets has at
least three colors. Assign $\alpha,\beta,\gamma$ to $x,y,z$,
respectively.

The coloring is proper, and each of $x,y,z$ sees four colors.
Let $t\in\{u,v,w\}$. If $d_H(t)\ge r$, then $t$ already sees
at least $r$ colors in $H$. Otherwise, its neighbors in $H$ have
different colors, and its two new neighbors have distinct colors
outside $\varphi(N_H(t))$. Hence $t$ sees $d_H(t)+2=d_G(t)$
colors in $G$. The neighborhoods of all other vertices of $H$
are unchanged. Thus the coloring is $r$-dynamic.
\end{proof}

\section{Triangular grids}

\begin{proposition}[\cite{LAI20061997}]\label{prop:general-bounds}
For every nonempty graph $G$ and integer $r\geq 1$,
\[
\min\{r,\Delta(G)\}+1\leq\chi_r(G)\leq |V(G)|.
\]
\end{proposition}
\begin{proof}
A vertex of maximum degree and its neighbors require at least
$\min\{r,\Delta(G)\}+1$ colors. The upper bound follows by assigning a
 distinct color to each vertex.
\end{proof}

For an integer $n\ge1$, let $T_n$ be the triangular grid with vertex set
\[
  V(T_n)=\{(i,j)\in\mathbb Z_{\geq 0}^2:i+j\leq n\},
\]
where two vertices are adjacent if their difference belongs to
\[
  D=\{(1,0),(-1,0),(0,1),(0,-1),(1,-1),(-1,1)\}.
\]

\begin{observation}\label{obs:vecinos_grados}
  For every $v\in V(T_n)$, $N(v)=(v+D)\cap V(T_n)$.
  The three corners have degree $2$, the other boundary vertices have
  degree $4$, and the interior vertices have degree $6$. Consequently,
  \[
    \Delta(T_n)=
    \begin{cases}
      2,&\text{if }n=1,\\
      4,&\text{if }n=2,\\
      6,&\text{if }n\geq 3.
    \end{cases}
  \]
\end{observation}

\begin{theorem}\label{teo:grids-general}
  For every $n\geq 1$, $\chi_r(T_n)\leq r+2$ for $r\in\{4,5\}$, and
  \[
    \chi_r(T_n)=
    \begin{cases}
      3,&\text{if }1\le r\le2,\\
      3,&\text{if }r=3\text{ and }n=1,\\
      4,&\text{if }r=3\text{ and }n\geq 2,\\
      |V(T_n)|,&\text{if }r\ge6\text{ and }n\leq 2,\\
      7,&\text{if }r\ge6\text{ and }n\geq 3.
    \end{cases}
  \]
\end{theorem}

\begin{proof}
For $r\in\{1,2\}$, define $\phi(i,j)=(i+2j)\bmod 3$. Along an edge, the color changes by
$\pm1$ or $\pm2$ modulo $3$, so $\phi$ is proper. Every vertex of $T_n$
belongs to a triangle, and hence has two adjacent neighbors with distinct
colors. Thus $\phi$ is $2$-dynamic. Since $T_n$ contains a triangle,
$\chi_1(T_n)=\chi_2(T_n)=3$.
Suppose now that $r=3$.
If $n=1$, then $T_1=K_3$ and $\chi_3(T_1)=3$. Assume $n\geq 2$ and define
\[
  \phi(i,j)=2(j\bmod 2)+(i\bmod 2).
\]
Identifying each color with its pair of coordinate parities, the three
edge directions change respectively the first coordinate, the second
coordinate, or both. Thus $\phi$ is proper. Every noncorner vertex has
a neighbor in each of these three directions, so its neighborhood
contains all three colors different from its own. The two neighbors of
each corner are adjacent and therefore have distinct colors. Hence
$\phi$ is $3$-dynamic. Since $\Delta(T_n)\geq 4$,
Proposition~\ref{prop:general-bounds} gives the reverse inequality,
and $\chi_3(T_n)=4$.
For $r=6$, define $\phi(i,j)=(i+5j)\bmod 7$. The six possible neighbor offsets
change the color by
\[
  \pm1,\quad\pm5,\quad\pm4\pmod 7,
\]
which are precisely the six nonzero residues modulo $7$. Therefore
$\phi$ is proper, and the neighbors of every vertex have pairwise
distinct colors. In particular, $\phi$ is $6$-dynamic.
For $n\geq 3$, Proposition~\ref{prop:general-bounds} and
$\Delta(T_n)=6$ give $\chi_6(T_n)=7$.
For $n=1$, we have $T_1=K_3$ and $\chi_6(T_1)=3$.
Finally, $\Delta(T_2)=4$ and every two vertices of $T_2$ are at distance
at most $2$. In a $6$-dynamic coloring of $T_2$, adjacent vertices have
distinct colors by properness, and vertices at distance $2$ have distinct
colors because they share a neighbor whose neighbors must all have
distinct colors. Hence all six vertices receive distinct colors,
and $\chi_6(T_2)=6$.
Since $\Delta(T_n)\le6$, these equalities also hold for $r\ge6$.
Now suppose that $r=4$.
For $n\in\{1,2\}$, assigning distinct colors to all vertices uses at most $6$ colors.
Assume $n\geq 3$ and define, with all values taken modulo $6$,
\[
  \phi(i,j)=
  \begin{cases}
    i\bmod 6,&j=0,\\
    (4-j)\bmod 6,&i=0\text{ and }j>0,\\
    (5+i-j)\bmod 6,&i,j>0.
  \end{cases}
\]
For $v\in V(T_n)$, put
\[
  R(v)=\{(\phi(u)-\phi(v))\bmod 6:u\in N(v)\}.
\]
For the corners, direct substitution gives
\[
  R(0,0)=R(0,n)=\{1,3\},\qquad R(n,0)=\{3,5\}.
\]
For the remaining vertices, let
\[
  A(v)=
  \begin{cases}
    \{1,5\},&v=(i,j)\text{ with }i+j<n,\\
    \varnothing,&v=(i,j)\text{ with }i+j=n.
  \end{cases}
\]
Substituting the neighbors from Observation~\ref{obs:vecinos_grados}
gives the following table:
\[
\begin{array}{ccl}
  v&\text{conditions}&R(v)\\ \hline
  (1,0)&&\{1,2,4,5\}\\
  (i,0)&2\leq i<n&\{1,3,4,5\}\\
  (0,1)&&\{2,3,4,5\}\\
  (0,j)&2\leq j<n&\{1,2,3,5\}\\
  (1,1)&&\{1,2,3,4,5\}\\
  (1,j)&2\leq j\leq n-1&\{1,2,3,4\}\cup A(v)\\
  (i,1)&2\leq i\leq n-1&\{2,3,4,5\}\cup A(v)\\
  (i,j)&i,j\geq2,\ i+j\leq n&\{1,2,4,5\}
\end{array}
\]
No set $R(v)$ contains $0$, so $\phi$ is proper. Moreover, the corners
see two colors and every other vertex sees at least four colors.
Thus $\phi$ is $4$-dynamic and $\chi_4(T_n)\leq 6$.
Finally, suppose that $r=5$.
Every $6$-dynamic coloring is $5$-dynamic, and therefore
\[
  \chi_5(T_n)\leq\chi_6(T_n)\leq 7.
\]
For completeness, $\chi_5(T_1)=3$. The distance-$2$ argument used above
also gives $\chi_5(T_2)=6$, since $\Delta(T_2)=4$.
For $n\geq3$, Proposition~\ref{prop:general-bounds} gives
$\chi_5(T_n)\geq6$.
\end{proof}

\end{document}